\documentclass[11pt]{article}
\usepackage[margin=0.94in]{geometry}
\usepackage{amsmath,amssymb,amsthm,mathtools}
\usepackage{enumitem}
\usepackage{microtype}
\usepackage[colorlinks=true,linkcolor=blue,citecolor=blue,urlcolor=blue]{hyperref}
\numberwithin{equation}{section}
\newtheorem{theorem}{Theorem}[section]
\newtheorem{lemma}[theorem]{Lemma}
\newtheorem{proposition}[theorem]{Proposition}
\newtheorem{corollary}[theorem]{Corollary}
\theoremstyle{definition}

\theoremstyle{remark}
\newtheorem{remark}[theorem]{Remark}
\newtheorem{example}[theorem]{Example}
\title{Finite Differences and Total Nonnegativity\\of Polynomial Translation}
\author{Xiaofan Qiao$^{1}$ \qquad Guanwu Liu$^{1,*}$\\[6pt]
\small $^{1}$School of Mathematics and Statistics, Shandong University of Technology,\\[2pt] Zibo, Shandong 255000, China\\[3pt]
\small \textit{E-mail:} \href{mailto:qiaoxiaofanylys@hotmail.com}{qiaoxiaofanylys@hotmail.com} (Xiaofan Qiao)\\[2pt]
\small \href{mailto:liuguanwu@hotmail.com}{liuguanwu@hotmail.com} (Guanwu Liu)\\[3pt]
\small $^{*}$Corresponding author: \href{mailto:liuguanwu@hotmail.com}{liuguanwu@hotmail.com}}
\date{}
\begin{document}
\maketitle

\begin{abstract}
Let $f(x)=\sum_{j=0}^{n}a_jx^j$ be a polynomial with nonnegative coefficients, and let $f(x+s)=\sum_{k=0}^{n}b_k(s)x^k$, where $s>0$. For the normalized coefficients $u_k(s)=s^kb_k(s)/\binom{n}{k}$, we prove that the sequence $(u_0(s),\ldots,u_n(s))$ is completely monotone, that is, all its alternating finite differences are nonnegative. We also establish sharp inequalities between $b_k(s)$ and $b_\ell(s)$ for arbitrary indices. For any $0<t_1<\cdots<t_m$, the matrix $U=(u_k(t_q))_{0\leq k\leq n,\ 1\leq q\leq m}$ is totally nonnegative. The positivity of the minors of $U$ is determined by the indices of the positive coefficients of $f(x)$. As an application, we study normalized face numbers of simplicial complexes and express the Charney--Davis quantity in terms of finite differences.
\end{abstract}


\section{Introduction}
Let $f(x)=\sum_{j=0}^{n}a_jx^j$ be a polynomial with nonnegative coefficients. A natural question is how the coefficients of $f(x)$ behave when $x$ is replaced by $x+s$, where $s>0$. Boros and Moll \cite{BorosMoll} proved that the coefficients of $f(x+1)$ form a unimodal sequence whenever $0\leq a_0\leq a_1\leq\cdots\leq a_n$. Alvarez et al. \cite{AlvarezEtAl} later extended this result to translations by positive integers. Wang and Yeh \cite{WangYeh} proved unimodality for every positive translation under the same monotonicity assumption. They also studied the locations of the peaks and gave sufficient conditions on $n$ and $s$ for the peak to be unique and occur at $\lceil(n-s)/(s+1)\rceil$. Dou and Yang \cite{DouYang} later studied how the leftmost and rightmost peak positions vary with the translation parameter. Other related results concern log-concavity and coefficient ratios \cite{Brenti,WangLogConcavity,ChenYangZhou}. Under the weaker assumption that the original coefficients are merely nonnegative, Wang and Yeh \cite[Lemma 2.2]{WangYeh} showed that the coefficients of $f(x+s)$ are nonincreasing for $k\geq\lceil(n-s)/(s+1)\rceil$. These results raise the question of what further properties of the coefficients of $f(x+s)$ follow solely from the nonnegativity of the coefficients of $f(x)$.

Write
\[
f(x+s)=\sum_{k=0}^{n}b_k(s)x^k.
\]
The binomial theorem gives
\begin{equation}\label{eq:translation}
 b_k(s)=\sum_{j=k}^{n}\binom jk a_js^{j-k},\quad 0\leq k\leq n.
\end{equation}
For $s>0$, we normalize these coefficients by setting
\begin{equation}\label{eq:normalized}
 u_k(s)=\frac{s^kb_k(s)}{\binom nk},\quad 0\leq k\leq n.
\end{equation}
Multiplication by $s^k$ changes the power $s^{j-k}$ in \eqref{eq:translation} to $s^j$. The identity
\[
 \frac{\binom jk}{\binom nk}
 =\frac{\binom{n-k}{j-k}}{\binom nj}
\]
then gives
\[
 u_k(s)=\sum_{j=k}^{n}\frac{a_js^j}{\binom nj}\binom{n-k}{j-k}.
\]
Thus each normalized coefficient is a binomially weighted sum of the terms $a_js^j/\binom nj$ with $j\geq k$. This representation is useful because Pascal's identity gives an explicit formula for each alternating finite difference.

Complete monotonicity of infinite sequences is closely related to the classical Hausdorff moment problem \cite{Hausdorff,LiuPego}. Here we consider finite sequences. For a finite sequence $v=(v_0,\ldots,v_n)$, define its forward difference by $\Delta v_k=v_{k+1}-v_k$ for $0\leq k<n$. Set $\Delta^0v_k=v_k$ and define higher-order differences by iteration. The sequence $v$ is called \emph{completely monotone} if
\[
 (-1)^m\Delta^m v_k\geq0
\]
for all nonnegative integers $k,m$ with $k+m\leq n$.

Our first theorem gives an explicit formula for the alternating finite differences of the normalized coefficients and characterizes the resulting sequences. Throughout this paper, binomial coefficients with a lower index outside the range from zero to the upper index are taken to be zero.

\begin{theorem}\label{thm:positive-differences}
\begin{enumerate}[label=\textup{(\roman*)}]
\item For all nonnegative integers $k,m$ with $k+m\leq n$,
\begin{equation}\label{eq:positive-difference}
 (-1)^m\Delta^m u_k(s)=\sum_{j=k}^{n-m}\frac{a_js^j}{\binom nj}\binom{n-k-m}{j-k}\geq0.
\end{equation}
In particular, $(u_0(s),\ldots,u_n(s))$ is completely monotone.
\item A real sequence $v=(v_0,\ldots,v_n)$ is completely monotone if and only if there exist nonnegative numbers $a_0,\ldots,a_n$ such that
\[
 v_k=\sum_{j=k}^{n}\binom{n-k}{j-k}\frac{a_js^j}{\binom nj},
 \quad 0\leq k\leq n.
\]
These numbers are uniquely determined by $v$ and are given by
\begin{equation}\label{eq:recover-a}
 a_k=\frac{\binom nk}{s^k}(-1)^{n-k}\Delta^{n-k}v_k,\quad 0\leq k\leq n.
\end{equation}
\end{enumerate}
\end{theorem}

The inverse characterization follows from classical binomial inversion. In particular, a finite sequence is completely monotone if and only if the $n+1$ inequalities $(-1)^{n-k}\Delta^{n-k}v_k\geq0$ hold for $0\leq k\leq n$. We also interpret the alternating differences by assigning weights to subsets of $[n]$.

Complete monotonicity implies that $u_k(s)\geq u_\ell(s)$ whenever $k<\ell$. In terms of the coefficients of $f(x+s)$, this yields the following sharp comparison.

\begin{theorem}\label{prop:sharp}
For $0\leq k<\ell\leq n$, we have
\begin{equation}\label{eq:weighted-arbitrary}
 b_k(s)\geq s^{\ell-k}\frac{\binom nk}{\binom n\ell}b_\ell(s).
\end{equation}
The factor on the right-hand side is best possible. Equality holds if and only if $a_k=\cdots=a_{n-1}=0$. Moreover, $b_k(s)\geq b_\ell(s)$ holds if and only if
\begin{equation}\label{eq:sharp-condition}
 s^{\ell-k}\geq\frac{\binom n\ell}{\binom nk}.
\end{equation}
\end{theorem}

For $\ell=k+1$, the condition reduces to $s\geq(n-k)/(k+1)$, recovering the adjacent-index inequality in \cite[Lemma 2.2]{WangYeh}. The sharp threshold also allows comparisons between nonadjacent coefficients even when the intervening coefficients are not monotone.

We next consider the normalized coefficients at distinct translation parameters. Let $0<t_1<\cdots<t_m$ and form the matrix
\[
 U=(u_k(t_q))_{0\leq k\leq n,\ 1\leq q\leq m}.
\]
A real matrix is called \emph{totally nonnegative} if all its minors are nonnegative. The Pascal and generalized Vandermonde matrices are classical examples in total positivity theory \cite{FallatJohnson,Karlin}. Writing $U$ as a product of the upper Pascal matrix, a diagonal matrix, and a generalized Vandermonde matrix leads to the following result.

\begin{theorem}\label{thm:TN}\label{thm:explicit-support}
Let $0<t_1<\cdots<t_m$, and let $S=\{j:a_j>0\}=\{\sigma_1<\cdots<\sigma_r\}$ be the set of indices of the positive coefficients of $f$. Then we have:
\begin{enumerate}[label=\textup{(\roman*)}]
\item the matrix $U$ is totally nonnegative;
\item every minor of order $p>r$ is zero. For $1\leq p\leq\min\{r,m\}$, let $I=\{i_1<\cdots<i_p\}$ and $J=\{j_1<\cdots<j_p\}$ be row and column index sets of $U$, respectively. Then
\[
 \det U[I,J]>0\quad\Longleftrightarrow\quad
 i_a\leq\sigma_{r-p+a}\quad(1\leq a\leq p).
\]
\end{enumerate}
\end{theorem}

In particular, for fixed $n$ and $m$, the positions of the positive coefficients determine which minors vanish, independently of the values of these coefficients and the choice of ordered positive parameters. The criterion also determines the bases of the associated row and column matroids. An example in Section~4 illustrates how it determines the positive and vanishing minors directly from the indices of the positive coefficients.

As an application, we consider normalized face numbers of simplicial complexes. The $f$-vector and the $h$-vector are related by the classical $f$--$h$ relation \cite[Chapter 2]{StanleyBook}. For Cohen--Macaulay complexes, the nonnegativity of the $h$-vector \cite{StanleyCM,StanleyBook} yields nonnegativity properties of the corresponding finite differences. We further express the Charney--Davis quantity, introduced in the study of the Charney--Davis conjecture \cite{CharneyDavis,ReinerStantonWelker}, in terms of these differences and discuss several cases in which its nonnegativity is known \cite{Athanasiadis,Karu}. This expression does not resolve the general Charney--Davis conjecture.

The paper is organized as follows. Section~2 proves Theorem~\ref{thm:positive-differences} and discusses the relations between the two Pascal matrices and the combinatorial interpretation. Section~3 proves Theorem~\ref{prop:sharp} and derives further coefficient inequalities. Section~4 proves Theorem~\ref{thm:TN} and determines the rank and associated matroids. Section~5 applies the finite-difference formulas to simplicial complexes. Section~6 contains the concluding remarks.

\section{Complete monotonicity and inverse characterization}
We prove Theorem~\ref{thm:positive-differences} by using Pascal's identity and binomial inversion. We then give a combinatorial interpretation of the finite-difference formula.
\subsection{Positive finite differences and inverse characterization}

\begin{lemma}\label{lem:kernel}
Define
$r_k^{(j)}=\binom jk/\binom nk$ for $0\leq j\leq n$ and $0\leq k\leq n$.
Then, for nonnegative integers $k,m$ with $k+m\leq n$, we have
\begin{equation}\label{eq:kernel-diff}
 (-1)^m\Delta^m r_k^{(j)}
 =\frac{\binom{n-k-m}{j-k}}{\binom nj}\geq0.
\end{equation}
\end{lemma}
\begin{proof}
The identity
\[
 r_k^{(j)}=\frac{\binom{n-k}{n-j}}{\binom nj}
\]
and Pascal's identity give
\[
 (-1)^m\Delta^m r_k^{(j)}
 =\frac{\binom{n-k-m}{n-j-m}}{\binom nj}
 =\frac{\binom{n-k-m}{j-k}}{\binom nj},
\]
the nonnegativity follows from the convention on binomial coefficients.
\end{proof}

\begin{proof}[Proof of Theorem~\ref{thm:positive-differences}(i)]
By \eqref{eq:translation} and \eqref{eq:normalized},
\[
 u_k(s)=\sum_{j=0}^{n}a_js^j r_k^{(j)}.
\]
Applying Lemma~\ref{lem:kernel} gives
\[
 (-1)^m\Delta^m u_k(s)
 =\sum_{j=k}^{n-m}\frac{a_js^j}{\binom nj}
 \binom{n-k-m}{j-k}\geq0,
\]
thus $(u_0(s),\ldots,u_n(s))$ is completely monotone.
\end{proof}

\begin{corollary}\label{cor:equality}
Let $m\geq1$ and $k+m\leq n$. Then
\[
 (-1)^m\Delta^m u_k(s)=0
 \quad\Longleftrightarrow\quad
 a_k=a_{k+1}=\cdots=a_{n-m}=0.
\]
\end{corollary}
\begin{proof}
In \eqref{eq:positive-difference}, the factor multiplying $a_j$ is strictly positive for every $k\leq j\leq n-m$. Since all $a_j$ are nonnegative, the sum vanishes exactly when all coefficients in this range are zero.
\end{proof}

The following identity is the usual binomial inversion with the order of the indices reversed.
\begin{lemma}\label{lem:upper-inversion}
Let $v_0,\ldots,v_n$ be an arbitrary real sequence. For
$0\leq k\leq n$, set
\[
 \xi_k=(-1)^{n-k}\Delta^{n-k}v_k.
\]
Then
\begin{equation}\label{eq:upper-inversion}
 v_k=\sum_{j=k}^{n}\binom{n-k}{j-k}\xi_j,
 \quad 0\leq k\leq n.
\end{equation}
\end{lemma}
\begin{proof}
Let $w_i=v_{n-i}$ for $0\leq i\leq n$, then
\[
 \Delta^i w_0=(-1)^i\Delta^i v_{n-i}=\xi_{n-i}.
\]
By classical binomial inversion, we have
\[
 w_i=\sum_{h=0}^i\binom ih\Delta^h w_0
     =\sum_{h=0}^i\binom ih\xi_{n-h},
\]
taking $i=n-k$ and $j=n-h$ gives \eqref{eq:upper-inversion}.
\end{proof}

\begin{proof}[Proof of Theorem~\ref{thm:positive-differences}(ii)]
If the required polynomial exists, part (i) shows that $v$ is completely monotone. Conversely, suppose that
\[
 (-1)^{n-k}\Delta^{n-k}v_k\geq0,\qquad 0\leq k\leq n.
\]
Define $a_k$ by \eqref{eq:recover-a}, then $a_k\geq0$ for every $k$. For $f(x)=\sum_{j=0}^n a_jx^j$, the binomial theorem and Lemma~\ref{lem:upper-inversion} give
\[
\begin{aligned}
 u_k(s)&=\sum_{j=k}^n\binom{n-k}{j-k}\frac{a_js^j}{\binom nj}\\
 &=\sum_{j=k}^n\binom{n-k}{j-k}(-1)^{n-j}\Delta^{n-j}v_j\\
 &=v_k.
\end{aligned}
\]
Thus $v$ has the required representation and is completely monotone by part (i). Uniqueness follows from \eqref{eq:recover-a}.
\end{proof}

\begin{example}
For the binomial polynomial $f(x)=(1+x)^n$, the translated
polynomial is
\[
 f(x+s)=(1+s+x)^n,
 \qquad
 b_k(s)=\binom nk(1+s)^{n-k}.
\]
Hence
\[
 u_k(s)=s^k(1+s)^{n-k}.
\]
Taking finite differences gives
\[
 (-1)^m\Delta^m u_k(s)
 =s^k(1+s)^{n-k-m},
 \qquad k,m\geq0,\quad k+m\leq n.
\]
Thus every alternating finite difference is positive for $s>0$.
\end{example}

\subsection{Relations between Pascal matrices}
\begin{lemma}\label{lem:lower-pascal}
Let $c_0,\ldots,c_n$ be real numbers and define
\begin{equation}\label{eq:lower-pascal}
 v_k=\sum_{j=0}^{k}\binom kjc_j,\quad 0\leq k\leq n.
\end{equation}
For all nonnegative integers $k,m$ with $k+m\leq n$, we have
\begin{equation}\label{eq:lower-difference}
 \Delta^m v_k=\sum_{r=0}^{k}\binom kr c_{r+m}.
\end{equation}
In particular, $c_m=\Delta^m v_0$ for $0\leq m\leq n$, and all forward differences of $v$ are nonnegative if and only if all $c_j$ are nonnegative.
\end{lemma}
\begin{proof}
By Pascal's identity, we get
\[
\Delta v_k=\sum_{j=1}^{k+1}\binom{k}{j-1}c_j
=\sum_{r=0}^{k}\binom kr c_{r+1}.
\]
Iterating this identity gives \eqref{eq:lower-difference}, and taking $k=0$ yields $c_m=\Delta^m v_0$. The equivalence follows from these two identities.
\end{proof}

Let $P=(\binom ij)_{0\leq i,j\leq n}$ be the lower Pascal matrix, where $\binom ij=0$ for $j>i$. For background on Pascal matrices, see \cite{BrawerPirovino}. Let $R=R_n$ be the reversal matrix, defined by $(Rx)_k=x_{n-k}$ for a column vector $x=(x_0,\ldots,x_n)^T$. Set $Q=RPR$, then
\[
 (Qc)_k=\sum_{j=k}^{n}\binom{n-k}{j-k}c_j,
\]
where $c=(c_0,\ldots,c_n)^T$. Thus $Q$ is the upper Pascal matrix.

For $0\leq m\leq n$ and $0\leq k\leq n-m$, reversing the indices gives
\[
 \Delta^m(R_nx)_k=(-1)^m(\Delta^m x)_{n-m-k}.
\]
Since $Qc=RP(Rc)$, Lemma~\ref{lem:lower-pascal} shows that $Qc$ is completely monotone if and only if all $c_j$ are nonnegative. Taking $c_j=a_js^j/\binom nj$ gives $u_k(s)=(Qc)_k$. The same formula for the lower Pascal matrix will be used in Section~5 to study the $f$--$h$ relation.

We next give a combinatorial interpretation of \eqref{eq:positive-difference}. Let $[n]=\{1,\ldots,n\}$ and assign to each subset $S\subseteq[n]$ the weight
\[
 w(S)=\frac{a_{|S|}s^{|S|}}{\binom n{|S|}}.
\]
These weights are nonnegative.
For $A\subseteq[n]$, put $W(A)=\sum_{S\supseteq A}w(S)$. If $|A|=k$, counting supersets of $A$ by size gives
\[
 W(A)=\sum_{j=k}^{n}\binom{n-k}{j-k}\frac{a_js^j}{\binom nj}=u_k(s).
\]
Choose disjoint subsets $K,M\subseteq[n]$ with $|K|=k$ and $|M|=m$. By inclusion--exclusion,
\[
 \sum_{\substack{S\supseteq K\\S\cap M=\varnothing}}w(S)
 =\sum_{R\subseteq M}(-1)^{|R|}W(K\cup R)
 =\sum_{r=0}^{m}(-1)^r\binom mr u_{k+r}(s)
 =(-1)^m\Delta^m u_k(s).
\]
On the other hand, a subset of size $j$ containing $K$ and avoiding $M$ is obtained by choosing $j-k$ elements from the $n-k-m$ elements outside $K\cup M$. Hence
\[
 (-1)^m\Delta^m u_k(s)
 =\sum_{j=k}^{n-m}\binom{n-k-m}{j-k}\frac{a_js^j}{\binom nj}.
\]
This gives a combinatorial proof of \eqref{eq:positive-difference}.

\section{Sharp coefficient inequalities}
We first prove Theorem~\ref{prop:sharp} and then derive further inequalities from complete monotonicity.

\subsection{Sharp coefficient comparisons}

\begin{proof}[Proof of Theorem~\ref{prop:sharp}]
By Theorem~\ref{thm:positive-differences}(i), we have
$u_k(s)\geq u_\ell(s)$. Substituting the definition of
the normalized coefficients gives \eqref{eq:weighted-arbitrary}.

For $f(x)=x^n$, we have $b_r(s)=\binom nr s^{n-r}$, and hence
\[
 \frac{b_k(s)}{b_\ell(s)}
 =s^{\ell-k}\frac{\binom nk}{\binom n\ell}.
\]
Thus equality holds in \eqref{eq:weighted-arbitrary}, so its
factor is best possible. Since $b_\ell(s)\geq0$, condition
\eqref{eq:sharp-condition} implies $b_k(s)\geq b_\ell(s)$.
The same choice $f(x)=x^n$ shows that this condition is necessary.

Equality in \eqref{eq:weighted-arbitrary} is equivalent to
$u_k(s)=u_\ell(s)$. Since the sequence is nonincreasing, this
forces $u_k(s)=u_{k+1}(s)$. By Corollary~\ref{cor:equality}
with $m=1$, this is equivalent to
$a_k=\cdots=a_{n-1}=0$. Conversely, this condition makes
$u_k(s)=u_\ell(s)$.
\end{proof}

For $0\leq k<n$, taking $m=1$ in \eqref{eq:positive-difference} and simplifying the binomial factors gives
\begin{equation}\label{eq:adjacent-normalized}
 u_k(s)-u_{k+1}(s)=\frac{\sum_{j=k}^{n-1}\binom jk(n-j)a_js^j}{\binom nk(n-k)}.
\end{equation}
Multiplying by $(n-k)\binom nk/s^k$ yields
\begin{equation}\label{eq:adjacent-b}
 (n-k)b_k(s)-s(k+1)b_{k+1}(s)
 =\sum_{j=k}^{n-1}\binom jk(n-j)a_js^{j-k}\geq0.
\end{equation}

\begin{remark}
For $\ell=k+1$, condition \eqref{eq:sharp-condition} becomes
$s\geq(n-k)/(k+1)$. Equivalently,
$k\geq\lceil(n-s)/(s+1)\rceil$, which is the adjacent-index
threshold in Wang and Yeh \cite[Lemma 2.2]{WangYeh}. Thus their adjacent-index inequality is recovered as a special case
of Theorem~\ref{prop:sharp}. For arbitrary $k<\ell$, the sharp
threshold can be written as
\[
 s\geq\left(\prod_{r=k}^{\ell-1}\frac{n-r}{r+1}\right)^{1/(\ell-k)}.
\]
This condition is obtained by combining the binomial ratios, but it
need not force each intermediate adjacent comparison to hold. Hence
Theorem~\ref{prop:sharp} gives a sharp comparison for each pair
of indices, without requiring the intervening coefficients to be monotone.
For example, take $n=4$, $k=1$, and $\ell=3$. The threshold is $s=1$.
At this value, $b_1(1)\geq b_3(1)$ holds for every polynomial of degree at most four with nonnegative coefficients.
However, for $f(x)=x^4$, the translated coefficients are $1,4,6,4,1$, so $b_1(1)<b_2(1)$.
\end{remark}

\begin{proposition}\label{prop:product}
For $0\leq i<j\leq n$,
\begin{equation}\label{eq:reflected-product}
 b_i(s)b_{n-j}(s)\geq s^{2(j-i)}b_j(s)b_{n-i}(s).
\end{equation}
The exponent $2(j-i)$ is optimal if the inequality is required to hold for every $s>0$ and every polynomial with nonnegative coefficients.
\end{proposition}
\begin{proof}
By complete monotonicity, $u_i(s)\geq u_j(s)$ and $u_{n-j}(s)\geq u_{n-i}(s)$. Since the normalized coefficients are nonnegative,
\[
 u_i(s)u_{n-j}(s)\geq u_j(s)u_{n-i}(s).
\]
By the definition of $u_r(s)$, the left-hand side is
$s^{i+n-j}b_i(s)b_{n-j}(s)/(\binom ni\binom n{n-j})$, while the right-hand side is
$s^{j+n-i}b_j(s)b_{n-i}(s)/(\binom nj\binom n{n-i})$.
Using $\binom n{n-j}=\binom nj$ and $\binom n{n-i}=\binom ni$, and cancelling the common positive factors, gives \eqref{eq:reflected-product}.

To prove optimality of the exponent, take $f(x)=x^n$. Then
$b_r(s)=\binom nr s^{n-r}$, and consequently
\[
 b_i(s)b_{n-j}(s)
 =\binom ni\binom nj s^{n+j-i},
 \qquad
 b_j(s)b_{n-i}(s)
 =\binom nj\binom ni s^{n+i-j}.
\]
Thus equality holds in \eqref{eq:reflected-product}. If the exponent were replaced by $p$, validity for every $s>0$ would require
$s^{2(j-i)}\geq s^p$ for all $s>0$. Taking both $0<s<1$ and $s>1$ forces $p=2(j-i)$. Hence the exponent is optimal.
\end{proof}

For $0\leq k<n/2$, taking $\ell=n-k$ in
Theorem~\ref{prop:sharp} gives
\begin{equation}\label{eq:bottom}
 b_k(s)\geq s^{n-2k}b_{n-k}(s),
 \quad 0\leq k<n/2.
\end{equation}
For even $n$, the case $k=n/2$ is an equality. If $s\geq1$, then $s^{n-2k}\geq1$ for $0\leq k\leq n/2$, and \eqref{eq:bottom} gives $b_k(s)\geq b_{n-k}(s)$. Thus $b_k(s)\geq b_{n-k}(s)$ for all $k\leq n/2$. Conversely, if $0<s<1$, the choice $f(x)=x^n$ gives
$b_k(s)/b_{n-k}(s)=s^{n-2k}\binom nk/\binom n{n-k}=s^{n-2k}<1$
for every $k<n/2$. Hence the inequality fails. Thus, for $n\geq1$, $s\geq1$ is necessary and sufficient for $b_k(s)\geq b_{n-k}(s)$ to hold for every polynomial with nonnegative coefficients and all $k\leq n/2$.

\subsection{Further consequences and examples}
Let $\lambda_1,\ldots,\lambda_n\geq0$ and put
\[
 F(x)=\prod_{i=1}^{n}(x+\lambda_i)=\sum_{k=0}^{n}e_{n-k}(\lambda_1,\ldots,\lambda_n)x^k.
\]
For $s>0$, let $\mu_i=\lambda_i+s$. The translated polynomial is then
\[
 F(x+s)=\prod_{i=1}^{n}(x+\mu_i)
 =\sum_{k=0}^{n}e_{n-k}(\mu_1,\ldots,\mu_n)x^k.
\]

\begin{corollary}\label{cor:elementary}
For $0\leq k<n$,
\begin{equation}\label{eq:elementary-adjacent}
 (n-k)e_{n-k}(\mu_1,\ldots,\mu_n)
 \geq s(k+1)e_{n-k-1}(\mu_1,\ldots,\mu_n).
\end{equation}
For $0\leq k\leq n/2$,
\[
 e_{n-k}(\mu_1,\ldots,\mu_n)
 \geq s^{n-2k}e_k(\mu_1,\ldots,\mu_n).
\]
\end{corollary}
\begin{proof}
Since $b_k(s)=e_{n-k}(\mu_1,\ldots,\mu_n)$, the first
inequality follows from \eqref{eq:adjacent-b}, and the
second follows from \eqref{eq:bottom}. When $n$ is even
and $k=n/2$, the second inequality is an equality.
\end{proof}

More generally, Theorem~\ref{thm:positive-differences} gives
\[
 (-1)^m\Delta^m
 \left(\frac{s^k e_{n-k}(\mu_1,\ldots,\mu_n)}{\binom nk}\right)
 \geq0,\qquad k,m\geq0,\quad k+m\leq n,
\]
where the finite differences are taken with respect to $k$.

\begin{example}
Take $n=3$, $s=1$, and
$f(x)=2+3x+5x^2+7x^3$. Then
\[
 f(x+1)=17+34x+26x^2+7x^3,
\]
so $(b_0(1),b_1(1),b_2(1),b_3(1))=(17,34,26,7)$ and
\[
 (u_0(1),u_1(1),u_2(1),u_3(1))
 =\left(17,\frac{34}{3},\frac{26}{3},7\right).
\]
The alternating differences are
\[
 \begin{aligned}
 (-1)\Delta u_k(1)&=\left(\frac{17}{3},\frac83,\frac53\right),\\
 \Delta^2u_k(1)&=(3,1),\\
 (-1)^3\Delta^3u_0(1)&=2.
 \end{aligned}
\]
The highest differences recover the input coefficients:
\[
 a_3=7,\quad a_2=3\cdot\frac53=5,\quad
 a_1=3\cdot1=3,\quad a_0=2.
\]
\end{example}

\begin{proposition}\label{prop:no-curvature}
Let $f(x)=a_0+a_1x+a_2x^2$ with $a_0,a_1,a_2\geq0$. For the normalized translated coefficients,
\begin{equation}\label{eq:hankel}
 u_0(s)u_2(s)-u_1(s)^2
 =s^2\left(a_0a_2-\frac{a_1^2}{4}\right).
\end{equation}
Consequently, nonnegativity of the input coefficients alone implies neither log-convexity nor log-concavity of the normalized translated sequence.
\end{proposition}
\begin{proof}
For $n=2$, the translation formula gives
\[
 b_0(s)=a_0+a_1s+a_2s^2,
 \quad b_1(s)=a_1+2a_2s,
 \quad b_2(s)=a_2.
\]
The normalized coefficients are therefore
\[
 u_0(s)=a_0+a_1s+a_2s^2,
 \quad u_1(s)=\frac{a_1s+2a_2s^2}{2},
 \quad u_2(s)=a_2s^2.
\]
Substituting these expressions and collecting terms, we find
\[
\begin{aligned}
 u_0(s)u_2(s)-u_1(s)^2
 &=a_2s^2(a_0+a_1s+a_2s^2)
   -\frac{(a_1s+2a_2s^2)^2}{4}\\
 &=s^2\left(a_0a_2-\frac{a_1^2}{4}\right),
\end{aligned}
\]
which proves \eqref{eq:hankel}. For a nonnegative sequence of length three, log-convexity requires
$u_0u_2-u_1^2\geq0$, whereas log-concavity requires
$u_0u_2-u_1^2\leq0$. For $(a_0,a_1,a_2)=(1,0,1)$,
the expression in \eqref{eq:hankel} is positive, so log-concavity
fails. For $(a_0,a_1,a_2)=(0,1,1)$, it is negative, so
log-convexity fails. Thus neither property follows from
nonnegativity of the input coefficients alone.
\end{proof}

\begin{remark}
Every infinite completely monotone sequence is log-convex, as follows
from its Hausdorff moment representation and the Cauchy--Schwarz
inequality; see \cite{Hausdorff,LiuPego}. Proposition~\ref{prop:no-curvature}
shows that this implication need not hold for finite completely
monotone sequences. In particular, such a sequence need not extend
to an infinite completely monotone sequence.
\end{remark}

\begin{remark}
If $(a_0,\ldots,a_n)$ is log-concave with no internal zeros, then
$(s^kb_k(s))_{k=0}^n$ is log-concave by the classical log-concavity-preserving property of the linear transformation defined by the transpose of the Pascal matrix. See \cite[Introduction]{WangYeh}, where this property is
deduced from \cite[Theorem 2.5.3]{Brenti}. This observation is included for
comparison and is not used in our proofs. See also Stanley \cite{Stanley1989} for background on log-concavity.
\end{remark}

\section{Total nonnegativity and positive minors}
We prove Theorem~\ref{thm:TN} using the matrix factorization established in Section~2, and then derive its consequences for rank and matroids.

\subsection{Total nonnegativity across translation parameters}
\begin{proof}[Proof of Theorem~\ref{thm:TN}(i)]
Let $Q=RPR$ be the upper Pascal matrix and define
\[
 D=\operatorname{diag}\left(\frac{a_0}{\binom n0},\ldots,\frac{a_n}{\binom nn}\right),
 \qquad V=(t_q^j)_{0\leq j\leq n,\,1\leq q\leq m}.
\]
For $0\leq k\leq n$ and $1\leq q\leq m$, we have
\[
 (QDV)_{kq}=\sum_{j=k}^{n}\binom{n-k}{j-k}\frac{a_j}{\binom nj}t_q^j
 =u_k(t_q),
\]
so $U=QDV$.

It is well known that the lower Pascal matrix $P$ is totally nonnegative \cite{FallatJohnson}. Since $Q=RPR$, each minor of $Q$ is a minor of $P$ with both index orders reversed. The two reversal signs cancel, so $Q$ is totally nonnegative. The diagonal matrix $D$ is also totally nonnegative.

For $V$, choose row indices $0\leq j_1<\cdots<j_p\leq n$ and column indices $1\leq q_1<\cdots<q_p\leq m$. The corresponding minor is a generalized Vandermonde determinant. Its positivity is well known \cite{FallatJohnson}:
\[
 \det(t_{q_v}^{j_u})_{u,v=1}^{p}
 =\prod_{1\leq u<v\leq p}(t_{q_v}-t_{q_u})\,
 s_\lambda(t_{q_1},\ldots,t_{q_p}),
\]
where $\lambda=(j_p-p+1,j_{p-1}-p+2,\ldots,j_2-1,j_1)$ is a partition and $s_\lambda$ is the corresponding Schur polynomial. Each Vandermonde factor is positive, and the Schur polynomial takes positive values at positive arguments. Thus every minor of $V$ is positive. The Cauchy--Binet formula, applied to $U=QDV$, now proves that $U$ is totally nonnegative.
\end{proof}

\begin{corollary}\label{cor:cross}
For $0\leq k<\ell\leq n$ and $0<s<t$,
\begin{equation}\label{eq:cross-normalized}
 u_k(s)u_\ell(t)\geq u_k(t)u_\ell(s).
\end{equation}
Equivalently,
\begin{equation}\label{eq:cross-coeff}
 t^{\ell-k}b_k(s)b_\ell(t)\geq s^{\ell-k}b_k(t)b_\ell(s).
\end{equation}
If $a_n>0$, then
$\frac{u_k(s)}{u_\ell(s)}\geq\frac{u_k(t)}{u_\ell(t)}\geq1.$
\end{corollary}
\begin{proof}
The $2\times2$ minor of $U$ with rows $k,\ell$ and columns corresponding to $s,t$ is nonnegative by Theorem~\ref{thm:TN}, giving \eqref{eq:cross-normalized}. Substitution of the normalization gives \eqref{eq:cross-coeff}. If $a_n>0$, then $u_\ell(v)\geq a_nv^n>0$ for every $v>0$, so division is valid. The final lower bound follows from complete monotonicity.
\end{proof}

\subsection{Positive minors and rank}

Let
\[
 S=\{j\in\{0,\ldots,n\}:a_j>0\}
   =\{\sigma_1<\cdots<\sigma_r\}
\]
be the set of indices of the positive coefficients, as in Theorem~\ref{thm:TN}. We first recall a criterion for the positive minors of the upper Pascal matrix.

\begin{lemma}
\label{lem:pascal-strict}
Let
$I=\{i_1<\cdots<i_p\},\quad K=\{k_1<\cdots<k_p\}$
be subsets of $\{0,\ldots,n\}$. Then
\[
 \det Q[I,K]>0
 \quad\Longleftrightarrow\quad
 i_a\leq k_a\quad(1\leq a\leq p).
\]
If at least one of these inequalities fails, then $\det Q[I,K]=0$.
\end{lemma}

\begin{proof}
Put $A_a=n-i_{p+1-a}$ and $B_a=n-k_{p+1-a}$ for $1\leq a\leq p$.
Reversing both index orders gives
\[
 \det Q[I,K]=\det\left(\binom{A_a}{B_b}\right)_{a,b=1}^{p}.
\]
By the Lindström--Gessel--Viennot lemma \cite[Theorem 1]{GesselViennot}, this determinant counts families of
pairwise vertex-disjoint lattice paths from $(0,A_a)$ to $(B_a,B_a)$,
with unit east and south steps. The planar order of the sources and
sinks forces each source to be joined to the corresponding sink.
Such a family requires $B_a\leq A_a$ for every $a$. Conversely, if these inequalities hold, take each path
first east to $(B_a,A_a)$ and then south to $(B_a,B_a)$.
Since both sequences $(A_a)$ and $(B_a)$ are strictly increasing,
these paths are pairwise disjoint. Thus the determinant is positive
exactly when $B_a\leq A_a$ for every $a$, or equivalently,
$i_a\leq k_a$ for every $a$.
\end{proof}

\begin{proof}[Proof of Theorem~\ref{thm:TN}(ii)]
Apply Cauchy--Binet to $U=QDV$. Since $D$ is diagonal, only sets
$K\subseteq S$ contribute, giving
\begin{equation}\label{eq:support-cauchy-binet}
 \det U[I,J]=\sum_{\substack{K\subseteq S\\|K|=p}}\det Q[I,K]\left(\prod_{k\in K}\frac{a_k}{\binom nk}\right)\det V[K,J].
\end{equation}
If $p>r$, the sum is empty. Suppose $p\leq r$. Since every minor of $V$ is positive and every minor of $Q$ is nonnegative, the sum is positive if and only if some $p$-element subset $K=\{k_1<\cdots<k_p\}\subseteq S$ satisfies $\det Q[I,K]>0$. By Lemma~\ref{lem:pascal-strict}, this is equivalent to $i_a\leq k_a$ for all $a$ for some such $K$.

Every such subset satisfies $k_a\leq\sigma_{r-p+a}$. Equality holds simultaneously for the subset consisting of the largest $p$ elements of $S$. Thus the required subset exists if and only if $i_a\leq\sigma_{r-p+a}$ for all $a$.
\end{proof}

\begin{example}
Let $f(x)=1+x+x^4$, so that $n=4$ and
$S=\{0,1,4\}$. Choose three positive translation
parameters $0<t_1<t_2<t_3$. The resulting matrix is
\[
U=
\begin{pmatrix}
1+t_1+t_1^4 & 1+t_2+t_2^4 & 1+t_3+t_3^4\\
t_1/4+t_1^4 & t_2/4+t_2^4 & t_3/4+t_3^4\\
t_1^4 & t_2^4 & t_3^4\\
t_1^4 & t_2^4 & t_3^4\\
t_1^4 & t_2^4 & t_3^4
\end{pmatrix}.
\]
By Theorem~\ref{thm:TN}(ii), a $2\times2$ minor with
row set $\{0,3\}$ is positive, whereas every
$2\times2$ minor with row set $\{2,3\}$ is zero.
These conclusions hold for every choice of two columns.
Thus the theorem determines the zero pattern of the
minors directly from the indices of the positive
coefficients of $f(x)$, without requiring their
explicit evaluation.
\end{example}

\begin{corollary}\label{cor:STP}
Under the assumptions of Theorem~\ref{thm:TN}, suppose additionally that $a_j>0$ for every $0\leq j\leq n$. Then every square minor of $U$ is positive.
\end{corollary}
\begin{proof}
Here $r=n+1$ and $\sigma_a=a-1$. For any $p$-element row set, $i_a\leq n-p+a=\sigma_{r-p+a}$. The result follows from Theorem~\ref{thm:TN}(ii).
\end{proof}

The criterion is independent of the choice of columns. We next determine the rank and the associated matroids.

\begin{corollary}
\label{cor:rank}
With the notation above,
\[
 \operatorname{rank}(U)=\min\{r,m\}.
\]
\end{corollary}

\begin{proof}
Put $p=\min\{r,m\}$, by Theorem~\ref{thm:TN}(ii), all minors of order greater than $p$ vanish. If $p=0$, then $U=0$. Otherwise, take $I=\{\sigma_{r-p+1},\ldots,\sigma_r\}$ and any $p$-element column set $J$. The same theorem gives $\det U[I,J]>0$. Hence $\operatorname{rank}(U)=p$.
\end{proof}

For a matrix of rank $p$, the row matroid has as its bases the
$p$-element sets of linearly independent rows. The column matroid is
defined in the same way using columns. A Schubert matroid with upper
bounds $B=\{\beta_1<\cdots<\beta_p\}$ has as its bases the sets
$I=\{i_1<\cdots<i_p\}$ satisfying $i_a\leq\beta_a$ for
$1\leq a\leq p$. The uniform matroid $U_{p,m}$ has as its bases
all $p$-element subsets of an $m$-element ground set.

\begin{corollary}
\label{cor:matroids}
Let $p=\min\{r,m\}$ and put
\[
 B=\{\beta_1<\cdots<\beta_p\},\quad\beta_a=\sigma_{r-p+a}\quad(1\leq a\leq p).
\]
The row matroid of $U$ is the Schubert matroid with upper bounds
$B=\{\beta_1<\cdots<\beta_p\}$, and the column matroid is
the uniform matroid $U_{p,m}$.
\end{corollary}

\begin{proof}
If $p=0$, both matroids have rank zero and the empty set is their unique basis. Suppose $p>0$. A $p$-element row set $I$ is a basis of the row matroid if and only if some $p$-element column set $J$ satisfies $\det U[I,J]\ne0$. By Theorem~\ref{thm:TN}(ii), this holds precisely when $i_a\leq\sigma_{r-p+a}=\beta_a$ for every $a$. This is the componentwise description of the bases of the Schubert matroid with upper bounds given by $B$. See Ardila--Fink--Rinc\'on \cite{ArdilaFinkRincon}.

For the column matroid, take $I=B$. By Theorem~\ref{thm:TN}(ii), $\det U[B,J]>0$ for every $p$-element column set $J$. Thus every such set is a basis, and the column matroid is $U_{p,m}$.
\end{proof}

\begin{example}
Take $f(x)=1+x^2+x^4$, for which $n=4$ and
$S=\{0,2,4\}$. For four translation parameters
$0<t_1<t_2<t_3<t_4$, the associated matrix
$U$ is $5\times4$ and has rank $3$. Its row-matroid bases are
\[
\{0,1,2\},\quad \{0,1,3\},\quad \{0,1,4\},\quad
\{0,2,3\},\quad \{0,2,4\},
\]
and its column matroid is $U_{3,4}$. Thus Theorem~\ref{thm:TN} determines the zero pattern of the minors without requiring their explicit evaluation.
\end{example}

\section{An application to simplicial complexes}
We now apply the finite-difference formulas to face numbers and $h$-polynomials of simplicial complexes.
\subsection{Finite differences of normalized face numbers}
Let $\Gamma$ be a $(d-1)$-dimensional simplicial complex with
$f$-vector $(f_{-1},f_0,\ldots,f_{d-1})$, where $f_{-1}=1$, and
$h$-vector $(h_0,\ldots,h_d)$. Recall the standard relation
\[
 \sum_{i=0}^{d}f_{i-1}(t-1)^{d-i}
 =\sum_{j=0}^{d}h_jt^{d-j},
\]
or, equivalently,
$f_{i-1}=\sum_{j=0}^{i}\binom{d-j}{i-j}h_j.$
Set
\[
 v_i(\Gamma)=\frac{f_{i-1}(\Gamma)}{\binom di},
 \quad 0\leq i\leq d.
\]
The identity
$\binom{d-j}{i-j}/\binom di=\binom ij/\binom dj$
therefore gives the following representation in terms of the lower Pascal matrix
\[
 v_i(\Gamma)=\sum_{j=0}^{i}\binom ij
                  \frac{h_j(\Gamma)}{\binom dj}.
\]

\begin{theorem}
\label{thm:face-differences}
For nonnegative integers $i,r$ with $i+r\leq d$,
\[
 \Delta^r v_i(\Gamma)
 =\sum_{q=0}^{i}\binom iq
       \frac{h_{q+r}(\Gamma)}{\binom d{q+r}}.
\]
In particular,
\[
 h_r(\Gamma)=\binom dr\Delta^r v_0(\Gamma),
 \quad 0\leq r\leq d.
\]
Consequently, the following are equivalent:
\[
 h_j(\Gamma)\geq0\ (0\leq j\leq d)
 \quad\Longleftrightarrow\quad
 \Delta^r v_i(\Gamma)\geq0
 \quad(i,r\geq0,\ i+r\leq d).
\]
\end{theorem}

\begin{proof}
Apply Lemma~\ref{lem:lower-pascal} with
$c_j=h_j(\Gamma)/\binom dj$ to the normalized $f$--$h$ relation.
This gives the first identity. Taking $i=0$ gives the recovery
formula. The two identities show that the $h$-vector is nonnegative
if and only if all forward differences of
$(v_0(\Gamma),\ldots,v_d(\Gamma))$ are nonnegative.
\end{proof}

For a Cohen--Macaulay complex over a field, the $h$-vector is
nonnegative \cite{StanleyCM,StanleyBook}. Thus
Theorem~\ref{thm:face-differences} gives $\Delta^r v_i(\Gamma)\geq0$
for all $i,r\geq0$ with $i+r\leq d$. In particular, taking $r=1$ and
$r=2$ gives, respectively,
\[
 f_i\geq\frac{d-i}{i+1}f_{i-1}
 \qquad(0\leq i<d)
\]
and
\[
 \frac{f_{i-1}}{\binom di}
 -2\frac{f_i}{\binom d{i+1}}
 +\frac{f_{i+1}}{\binom d{i+2}}\geq0
 \qquad(0\leq i\leq d-2).
\]
The recovery formula also gives $h_1(\Gamma)=d\Delta v_0(\Gamma)$
when $d\geq1$.

The same finite-difference formula can be applied to translates of
$h$-polynomials. Write
\[
 h_\Gamma(t)=\sum_{j=0}^{d}h_j(\Gamma)t^j,
 \qquad
 h_\Gamma(t+s)=\sum_{k=0}^{d}B_k(s)t^k,
 \quad s>0,
\]
and define
$w_k(s)=s^kB_k(s)/\binom dk$. If $\Gamma$ is Cohen--Macaulay over a field, then $h_j(\Gamma)\geq0$ for all $j$. Applying Theorem~\ref{thm:positive-differences}(i) gives
\[
 (-1)^m\Delta^m w_k(s)
 =\sum_{j=k}^{d-m}
   \frac{h_j(\Gamma)s^j}{\binom dj}
   \binom{d-k-m}{j-k}\geq0,
 \quad k+m\leq d.
\]
Thus the normalized coefficients of every positive translate of the
$h$-polynomial form a completely monotone sequence. In particular, the
coefficient inequalities established in Section~3 apply to these
translates. If $\Gamma$ is the boundary complex of a simplicial convex
polytope, the $h$-vector also satisfies the Dehn--Sommerville relations
$h_j=h_{d-j}$, see \cite[Section 8.3]{Ziegler}.

\subsection{The Charney--Davis quantity in finite-difference coordinates}

Recall that a simplicial complex is flag if every set of pairwise
adjacent vertices is a face. We next consider the Charney--Davis quantity. Let
$\Gamma$ be a $(2e-1)$-dimensional Gorenstein$^*$ simplicial
complex, with $h$-polynomial
$h_\Gamma(t)=\sum_{j=0}^{2e}h_j(\Gamma)t^j.$
The Charney--Davis conjecture asserts that, if $\Gamma$ is flag, then
\[
 (-1)^e h_\Gamma(-1)
 =(-1)^e\sum_{j=0}^{2e}(-1)^j h_j(\Gamma)\geq0.
\]
Charney and Davis introduced this conjecture in \cite{CharneyDavis}. Following Reiner, Stanton, and Welker \cite{ReinerStantonWelker}, the quantity $(-1)^e h_\Gamma(-1)$ is called the Charney--Davis quantity.

By Theorem~\ref{thm:face-differences},
$h_j(\Gamma)=\binom{2e}{j}\Delta^jv_0(\Gamma)$.
Substituting this identity into the alternating sum gives
\begin{equation}\label{eq:CD-finite-difference}
 (-1)^e h_\Gamma(-1)
 =(-1)^e\sum_{j=0}^{2e}(-1)^j
 \binom{2e}{j}\Delta^jv_0(\Gamma).
\end{equation}
The symmetry of the $h$-vector of a Gorenstein$^*$ complex allows its
$h$-polynomial to be written uniquely in the form
\[
 h_\Gamma(t)=\sum_{i=0}^{e}
 \gamma_i(\Gamma)t^i(1+t)^{2e-2i}.
\]
Setting $t=-1$ gives
\[
 (-1)^e h_\Gamma(-1)=\gamma_e(\Gamma).
\]
Thus the conjecture is equivalent to $\gamma_e(\Gamma)\geq0$ for flag Gorenstein$^*$ complexes. Although the individual finite differences in \eqref{eq:CD-finite-difference} are nonnegative, their alternating sum need not be nonnegative on the basis of this fact alone.

\begin{example}
Let $\Gamma$ be a flag Gorenstein$^*$ simplicial complex of dimension
$3$ over a field. Then $d=4$, and the Dehn--Sommerville relations give the
$h$-vector in the form $(1,h_1,h_2,h_1,1)$. Substituting $t=-1$ into
its $h$-polynomial yields
\[
 h_\Gamma(-1)=1-h_1+h_2-h_1+1=h_2-2h_1+2.
\]
For a three-dimensional simplicial complex, the $f$--$h$ relation
specializes to
\[
 h_1=f_0-4,\qquad h_2=f_1-3f_0+6.
\]
Consequently,
\[
 \gamma_2(\Gamma)=h_\Gamma(-1)
 =(f_1-3f_0+6)-2(f_0-4)+2
 =f_1-5f_0+16.
\]
Thus, in dimension three, the Charney--Davis inequality is equivalent
to $f_1\geq5f_0-16$. The same quantity can be expressed in terms of
the finite differences of $v_0(\Gamma)$ by
\[
 \begin{aligned}
 \gamma_2(\Gamma)
 &=\sum_{j=0}^{4}(-1)^j\binom4j\Delta^jv_0(\Gamma)\\
 &=v_0(\Gamma)-4\Delta v_0(\Gamma)
   +6\Delta^2v_0(\Gamma)-4\Delta^3v_0(\Gamma)
   +\Delta^4v_0(\Gamma).
 \end{aligned}
\]

\end{example}

A further family for which the Charney--Davis quantity can be
calculated explicitly is obtained by taking joins of cycle complexes.
Here $C_m$ denotes the one-dimensional simplicial complex whose graph
is a cycle on $m$ vertices. Let $\Gamma=C_m*C_n$, where $m,n\geq4$.
Each cycle complex is a one-dimensional sphere and is flag for
$m,n\geq4$. Its $h$-polynomial is
\[
 h_{C_m}(t)=1+(m-2)t+t^2,
 \qquad
 h_{C_n}(t)=1+(n-2)t+t^2.
\]
The $h$-polynomial is multiplicative under joins
\cite[Chapter 2]{StanleyBook}, so
$h_\Gamma(t)=h_{C_m}(t)h_{C_n}(t)$. Evaluating each factor at $t=-1$
gives
\[
 h_\Gamma(-1)=(4-m)(4-n)=(m-4)(n-4).
\]
Since $m,n\geq4$, this product is nonnegative. It vanishes if either
cycle is a $4$-cycle and is positive when both $m$ and $n$ are greater
than $4$. In particular, when $m=n=4$, the complex $C_4*C_4$ is the
boundary complex of the four-dimensional cross-polytope. Its
$h$-polynomial is $(1+t)^4$, and its Charney--Davis quantity is zero.
Thus this family satisfies the Charney--Davis inequality, and its value
can also be written in the finite-difference form
\eqref{eq:CD-finite-difference}.

The preceding examples can be supplemented by barycentric subdivisions
of polytopal spheres. Let $P$ be a $2e$-dimensional convex polytope,
and let $\mathcal F(P)$ denote the poset of its nonempty proper faces,
ordered by inclusion. The order complex $\Delta(\mathcal F(P))$ has
one vertex for each proper nonempty face of $P$, and its simplices
correspond to chains of such faces. It is therefore the barycentric
subdivision of the boundary face structure of $P$. Since an order complex is
flag, this subdivision is a flag Gorenstein$^*$ simplicial complex.

More generally, let $X$ be a regular CW-sphere of dimension
$2e-1$, and let $P(X)$ be the poset of its nonempty cells, ordered
by inclusion. The order complex of $P(X)$ is the barycentric
subdivision of $X$. By Theorem 3.8 of Athanasiadis
\cite[Theorem 3.8]{Athanasiadis}, its $h$-polynomial has
nonnegative coefficients in its $\gamma$-expansion. This result
follows from the nonnegativity theorems for the $cd$-index due to
Karu and Stanley \cite{Karu,StanleyCD}. In particular, the last
$\gamma$-coefficient is nonnegative. Since
$(-1)^e h_\Gamma(-1)=\gamma_e(\Gamma)$, the Charney--Davis
quantity is nonnegative for these barycentric subdivisions. This
conclusion uses the cited positivity results and does not establish
the conjecture for arbitrary flag Gorenstein$^*$ complexes.

\section{Concluding remarks}

For each fixed $s>0$, the normalized coefficients of $f(x+s)$ form a completely monotone sequence whenever $f(x)$ has nonnegative coefficients. Conversely, every finite completely monotone sequence has a unique representation of this form for fixed $s$. The finite-difference formula also gives sharp comparisons between coefficients at arbitrary positions.

For any finite increasing sequence of positive translation parameters, the normalized coefficients form a totally nonnegative matrix. The positions of the positive coefficients of $f(x)$ determine exactly which minors are positive. The rank and the row and column matroids follow from this criterion.

The application to simplicial complexes illustrates how binomial normalization relates face numbers to finite differences. In particular, the Charney--Davis quantity can be expressed in terms of these differences. It would be interesting to determine whether additional conditions on a simplicial complex yield inequalities among these differences that imply the nonnegativity of this quantity.

\section*{Funding}
This work was supported by the National Natural Science Foundation of China (Grant No. 12401459) and the Natural Science Foundation of Shandong Province (Grant No. ZR2024QA075).

\section*{Declaration of competing interest}
The authors declare that they have no known competing financial interests or personal relationships that could have appeared to influence the work reported in this paper.


\begin{thebibliography}{99}
\footnotesize\raggedright\setlength{\itemsep}{0pt}\setlength{\parskip}{0pt}\setlength{\parsep}{0pt}
\bibitem{AlvarezEtAl} J. Alvarez, M. Amadis, G. Boros, D. Karp, V. H. Moll, and L. Rosales, An extension of a criterion for unimodality, \emph{Electron. J. Combin.} 8 (2001), no. 1, Paper R30, \url{https://doi.org/10.37236/1574}.
\bibitem{BorosMoll} G. Boros and V. H. Moll, A criterion for unimodality, \emph{Electron. J. Combin.} 6 (1999), no. 1, Paper R10, \url{https://doi.org/10.37236/1442}.
\bibitem{BrawerPirovino} R. Brawer and M. Pirovino, The linear algebra of the Pascal matrix, \emph{Linear Algebra Appl.} 174 (1992), 13--23, \url{https://doi.org/10.1016/0024-3795(92)90038-C}.
\bibitem{Brenti} F. Brenti, \emph{Unimodal, Log-Concave, and P\'olya Frequency Sequences in Combinatorics}, Mem. Amer. Math. Soc. 81 (1989), no. 413, viii+106 pp., \url{https://doi.org/10.1090/memo/0413}.
\bibitem{FallatJohnson} S. M. Fallat and C. R. Johnson, \emph{Totally Nonnegative Matrices}, Princeton University Press, Princeton, 2011.
\bibitem{Hausdorff} F. Hausdorff, Summationsmethoden und Momentfolgen I, \emph{Math. Z.} 9 (1921), 74--109.
\bibitem{Karlin} S. Karlin, \emph{Total Positivity}, Vol. I, Stanford University Press, Stanford, CA, 1968.
\bibitem{DouYang} D. Q. J. Dou and A. L. B. Yang, On the modes of polynomials derived from nondecreasing sequences, \emph{Electron. J. Combin.} 18 (2011), no. 1, Paper P1, \url{https://doi.org/10.37236/488}.
\bibitem{ChenYangZhou} W. Y. C. Chen, A. L. B. Yang, and E. L. F. Zhou, Ratio monotonicity of polynomials derived from nondecreasing sequences, \emph{Electron. J. Combin.} 17 (2010), no. 1, Paper N37, \url{https://doi.org/10.37236/486}.
\bibitem{GesselViennot} I. Gessel and G. Viennot, Binomial determinants, paths, and hook length formulae, \emph{Adv. Math.} 58 (1985), 300--321, \url{https://doi.org/10.1016/0001-8708(85)90121-5}.
\bibitem{LiuPego} J.-G. Liu and R. L. Pego, On generating functions of Hausdorff moment sequences, \emph{Trans. Amer. Math. Soc.} 368 (2016), no. 12, 8499--8518.
\bibitem{StanleyCM} R. P. Stanley, Cohen--Macaulay complexes, in \emph{Higher Combinatorics}, M. Aigner (ed.), Reidel, Dordrecht, 1977, pp. 51--62.
\bibitem{StanleyBook} R. P. Stanley, \emph{Combinatorics and Commutative Algebra}, 2nd ed., Progress in Mathematics 41, Birkh\"auser, Boston, 1996.
\bibitem{ArdilaFinkRincon} F. Ardila, A. Fink, and F. Rinc\'on, Valuations for matroid polytope subdivisions, \emph{Canad. J. Math.} 62 (2010), no. 6, 1228--1245.
\bibitem{Stanley1989} R. P. Stanley, Log-concave and unimodal sequences in algebra, combinatorics, and geometry, \emph{Ann. New York Acad. Sci.} 576 (1989), 500--534.
\bibitem{WangLogConcavity} Y. Wang, Linear transformations preserving log-concavity, \emph{Linear Algebra Appl.} 359 (2003), 161--167, \url{https://doi.org/10.1016/S0024-3795(02)00438-X}.
\bibitem{Ziegler} G. M. Ziegler, \emph{Lectures on Polytopes}, Graduate Texts in Mathematics 152, Springer-Verlag, New York, 1995.
\bibitem{WangYeh} Y. Wang and Y.-N. Yeh, Proof of a conjecture on unimodality, \emph{European J. Combin.} 26 (2005), no. 5, 617--627, \url{https://doi.org/10.1016/j.ejc.2004.04.012}.
\bibitem{Athanasiadis}
C. A. Athanasiadis, Gamma-positivity in combinatorics and geometry,
\emph{S\'em. Lothar. Combin.} 77 (2018), Article B77i, 64 pp.

\bibitem{ReinerStantonWelker} V. Reiner, D. Stanton, and V. Welker, The Charney--Davis quantity for certain graded posets, \emph{S\'em. Lothar. Combin.} 50 (2003), Article B50c, 13 pp.
\bibitem{CharneyDavis}
R. Charney and M. Davis, The Euler characteristic of a
nonpositively curved, piecewise Euclidean manifold,
\emph{Pacific J. Math.} 171 (1995), no. 1, 117--137.

\bibitem{Karu}
K. Karu, The cd-index of fans and posets,
\emph{Compos. Math.} 142 (2006), no. 3, 701--718,
\url{https://doi.org/10.1112/S0010437X06001928}.

\bibitem{StanleyCD}
R. P. Stanley, Flag $f$-vectors and the $cd$-index,
\emph{Math. Z.} 216 (1994), 483--499.
\end{thebibliography}
\end{document}